\documentclass[a4paper, 12pt]{amsart}
\usepackage[utf8]{inputenc}
\usepackage{amsthm,amsmath}
\usepackage{amsopn,amssymb}
\usepackage[dvipsnames]{xcolor}
\usepackage{fullpage,amsfonts,mathtools,mathrsfs}
\usepackage{aliascnt,enumerate,comment,xcolor,graphicx,tikz}
\usepackage{enumitem}
\usepackage[colorlinks=true, 
pdfstartview=FitV, linkcolor=blue, 
citecolor=blue, urlcolor=blue, backref = page]{hyperref}

\usepackage[msc-links, alphabetic]{amsrefs}

\usepackage[capitalise]{cleveref}
\usepackage{cancel}
\allowdisplaybreaks



\newtheorem{theorem}{Theorem}[section]

\newaliascnt{lemma}{theorem}
\newtheorem{lemma}[lemma]{Lemma}
\aliascntresetthe{lemma}

\newaliascnt{condition}{theorem}

\aliascntresetthe{condition}

\newaliascnt{corollary}{theorem}
\newtheorem{corollary}[corollary]{Corollary}
\aliascntresetthe{corollary}

\newaliascnt{proposition}{theorem}

\aliascntresetthe{proposition}

\theoremstyle{definition}
\newaliascnt{definition}{theorem}
\newtheorem{definition}[definition]{Definition}
\aliascntresetthe{definition}

\theoremstyle{remark}

\newaliascnt{remark}{theorem}

\aliascntresetthe{remark}

\allowdisplaybreaks

\numberwithin{equation}{section}

\DeclareMathOperator*{\E}{\mathbb{E}}

\usepackage{thmtools}
\usepackage[framemethod=TikZ]{mdframed}

\title{Furstenberg--S\'ark\"ozy theorem over the $S$-integers}

\author{Dev Ranjan Pandey}
\address{Department of Mathematics, Indian Institute of Science 
Education and Research Bhopal, Bhopal Bypass Road, Bhauri, Bhopal 462066, Madhya Pradesh, India}
\email{dev23@iiserb.ac.in}


\begin{document}

\begin{abstract}
  Let \(S\) be a finite subset of the primes
  and \(\mathbb{Z}_S\) denote the ring of \(S\)-integers of \(\mathbb{Q}\).
  We define a notion of upper density for
  the
  subsets of \(\mathbb{Z}_S\).
  Given any polynomial \(h(x) \in \mathbb{Z}_S[x]\) 
  such that \(h(\mathbb{Z}_S)\) intersects with 
  every nonzero ideal of \(\mathbb{Z}_S\),
  we prove that
  every subset of \(\mathbb{Z}_S\) with positive upper density 
  contains two distinct elements whose difference is 
  \(h(x)\) for some \(x \in \mathbb{Z}_S\). 
\end{abstract}

\maketitle

\section{Introduction}

\subsection{Motivation}

In 1977, using ergodic theoretic techniques, 
Furstenberg \cite{Furstenberg} proved that 
any positive upper density subset of the positive integers contains 
two distinct elements with perfect square difference.
S\'ark\"ozy \cite{Sarkozy} established a quantitative version 
of the above result in 1978
using Fourier analytic tools.
Green, Tao, and Ziegler \cite{TaoBlog} obtained a Fourier-free 
proof of the Furstenberg--S\'ark\"ozy theorem.
In 1978, Kamae and Mend\`es-France \cite{KamaeMendes} showed that 
given any polynomial \(h(x) \in \mathbb{Z}[x]\) which admits a root 
modulo every positive integer,
every positive upper density subset of the positive integers contains
two distinct elements with difference equal to \(h(x)\) for some integer \(x\).
A polynomial in \(\mathbb{Z}[x]\) which admits a root modulo every positive integer
is known as an \emph{intersective} polynomial.
In 2006, Lucier \cite{Lucier} proved that 
given any set \(A \subseteq [N] \coloneq \{1, \dots, N\}\) 
and any intersective polynomial 
\(h(x) \in \mathbb{Z}[x]\) of degree \(\kappa\),
if the difference set \(A-A\) avoids \(h(\mathbb{Z}) \setminus \{0\}\) then 
\[
  \frac{|A|}{N}
  \ll_h
  \frac{(\log \log N)^{\mu/(\kappa-1)}}{(\log N)^{1/(\kappa-1)}}
\]
holds,
where $\mu = 3$ when $\kappa = 2$, and $\mu = 2$ when $\kappa \geq 3$.
In the subsequent years, 
for different choices of an intersective polynomial \(h(x) \in \mathbb{Z}[x]\),
the upper bound for the density of \(A \subseteq [N]\), 
for which \(A-A\) avoids \(h(\mathbb{Z}) \setminus \{0\}\),
is improved by Rice \cite{Rice},
Bloom and Maynard \cite{BloomMaynard}, and
Green and Sawhney \cite{GreenSawhney}, among others.
For \(h(x) = x^2\) 
the best known upper bound 
for the density of such \(A \subseteq [N]\) is
\[
  \frac{|A|}{N}
  \ll
  e^{- c \left( \log N \log \log N \right)^{1/2}}
\]
for some absolute constant \(c > 0\),
due to Fan and Lott \cite{fan2026optimal}.
Recently, Adajar and others \cite{adajar2026extensions} proved that 
given any intersective polynomial \(h(x) \in \mathbb{Z}[x]\) and 
\(\mu \in (0, 1/2)\),
there exists \(c > 0\)
such that the density of \(A \subseteq [N]\) satisfies
\[
  \frac{|A|}{N}
  \ll_{h} 
  e^{- c (\log N)^{\mu}},
\]
provided \(A-A\) avoids \(h(\mathbb{N}) \setminus \{0\}\).

On the other hand, 
analogues of the 
Furstenberg--S\'ark\"ozy theorem have been established
in several other contexts as well.
For example, 
in finite fields by Bergelson and others \cite{BLM-finite-fields},
in function fields by Li \cite{Guoquan-function-fields},
and in the ring of integers of number fields by 
the author and Saha \cite{pandey-saha-furstenberg}.
In this article, we prove an analogue of the Furstenberg--S\'ark\"ozy theorem
over the ring of \(S\)-integers.

\subsection{Results obtained}

Let \(S\)
be 
a nonempty finite subset of the primes, and
\(q\) denote the product all elements of \(S\). 
Let \(\mathbb{Z}_S\) denote the ring of 
\(S\)-integers of \(\mathbb{Q}\), which is
defined as the smallest subring of \(\mathbb{Q}\) 
containing \(1/q\).
Given any positive integer \(N\), 
denote the set \(\{1, \dots, N\}\) by \([N]\) and the set 
\((1/q^N)[N q^N]\) by \(\mathcal{S}(N)\).
The upper density of a subset \(A\) 
of \(\mathbb{Z}_S \cap (0, \infty)\)
is defined as 
\[
  \limsup_{N \to \infty} \frac{|A \cap \mathcal{S}(N)|}{|\mathcal{S}(N)|}.
\]
Note that for any element \(n \in \mathbb{Z}_S \cap (0, \infty)\) with \(n  = um\),
where \(u\) is a unit in \(\mathbb{Z}_S\)
and \(m\) is the largest positive integer with \((m,q) = 1\), 
the upper density of \(n \mathbb{Z}_S\) in 
\(\mathbb{Z}_S \cap (0, \infty)\) is \(1/m\).
We prove the following result.

\begin{theorem} \label{quantitative main}
  Let \(h(x) \in \mathbb{Z}_S[x]\) be a polynomial of degree \(\kappa \geq 2\)
  such that for every nonzero element \(n \in \mathbb{Z}_S\) 
  there exist elements \(c, x \in \mathbb{Z}_S\) satisfying \(h(x) = cn\).
  Let \(N\) be a positive integer and \(A\) be a subset of 
  \(\mathcal{S}(N)\) such that 
  \(
    h(\mathbb{Z}_S) \cap (A-A) \subseteq \left\{ 0 \right\}.
  \)
  Then there exists a positive constant \(\varepsilon\) depending only on \(\kappa\)
  such that 
  \[
    \frac{|A|}{|\mathcal{S}(N)|}
    \ll_{\kappa, q, h}
    \frac{1}{(\log \log N)^\varepsilon}.
  \]
\end{theorem}

Note that the hypothesis on \(h\) 
in \cref{quantitative main} is 
necessary, 
and is
similar to the 
Furstenberg--S\'ark\"ozy theorem
for intersective polynomials over the integers.
Indeed, if 
\(h\) is a polynomial with coefficients in \(\mathbb{Z}_S\) 
such that for some nonzero \(n \in \mathbb{Z}_S\), 
there do not exist \(c, x \in \mathbb{Z}_S\) 
satisfying \(h(x) = cn\), 
then 
the set \(n \mathbb{Z}_S\) 
does not contain two distinct elements
whose difference is equal to \(h(x_0)\) 
for some \(x_0 \in \mathbb{Z}_S\).
Also note that 
\(n \mathbb{Z}_S\) 
has positive upper density
in \(\mathbb{Z}_S \cap (0, \infty)\).

The bound obtained in this article is weaker than 
those known for the classical case of the Furstenberg--S\'ark\"ozy theorem.
We prove \cref{Quantitative S-intersective}
using a density increment strategy,
and later we show that this implies \cref{quantitative main}.
A polynomial in \(\mathbb{Z}[x]\) is called \emph{\(S\)-intersective} 
if it admits a root modulo every positive integer \(m\) with \((m,q)=1\).

\begin{theorem} \label{Quantitative S-intersective}
  Let \(h(x) \in \mathbb{Z}[x]\) be an \(S\)-intersective polynomial 
  of degree \(\kappa \geq 2\).
  Let \(N\) be a positive integer and \(A\) be a subset of 
  \(\mathcal{S}(N)\) such that 
  \(
    h(\mathbb{Z}_S) \cap (A-A) \subseteq \left\{ 0 \right\}.
  \)
  Then there exists a positive constant \(\varepsilon\) depending only on \(\kappa\)
  such that 
  \[
    \frac{|A|}{|\mathcal{S}(N)|}
    \ll_{\kappa, q, h}
    \frac{1}{(\log \log N)^\varepsilon}.
  \]
\end{theorem}

Given any \(S\)-intersective polynomial \(h(x) \in \mathbb{Z}[x]\) of degree at least \(2\), 
any \(\delta > 0\), a sufficiently large positive integer \(N\)
and a subset \(A \subseteq \mathcal{S}(N)\) of density at least \(\delta\),
the above result implies the following.
There exists \(x \in \mathbb{Z}_S\) such that 
\(h(x) \neq 0\) and \(h(x) \in A - A\).
The following example shows that it cannot be ensured that 
there exists \(x \in \mathbb{Z}\) with 
\(h(x) \neq 0\) and \(h(x) \in A - A\).
Note that 
for every \(N\), 
the density of 
\[
  A = 
  \bigcup_{k = 0}^{\lceil N/q \rceil - 1}
  \left( 
    kq + \frac{1}{q^N} [q^N]
  \right)
\]
in \(\mathcal{S}(N)\) 
is at least \(1/q\),
and if \(q\) does not divide 
any element of \(h(\mathbb{Z})\),
then 
\(
  h(\mathbb{Z}) \cap (A-A) \subseteq \left\{ 0 \right\}.
\)

\subsection{Outline}

In \cref{Sec: density increment},
we prove a density increment result by extending the arguments of 
Green, Tao, and Ziegler \cite{TaoBlog}.
For a large positive integer \(N\),
we consider a subset \(A\) of \(\mathcal{S}(N)\),
the balanced function 
\(f = \mathbf{1}_A - (|A| / |\mathcal{S}(N)|) \mathbf{1}_{\mathcal{S}(N)}\),
and a polynomial \(h(x) \in \mathbb{Z}[x]\) of degree at least \(2\).
Under the assumption that the difference set \(A-A\) avoids 
\(h(\mathbb{Z}_S) \setminus \left\{ 0 \right\}\),
we show that 
the correlation between \(f\) and a shift of \(f\) by \(h\) is 
large in terms of the density of \(A\) in \(\mathcal{S}(N)\).
Applying the Cauchy--Schwarz and
the triangle inequalities and the pigeonhole principle, 
we show in \cref{Density increment} that there exists 
a sufficiently long arithmetic progression in \(\mathcal{S}(N)\)
on which the set \(A\) has larger density. 
The common difference of the obtained arithmetic progression 
is bounded in terms the polynomial \(h\).

For a given finite subset \(S\) of the primes, 
we define the notion of \(S\)-intersective polynomials 
and prove some properties of them in \cref{Sec: Intersective polynomials}.
In \cref{Auxiliary avoiding}, we prove that 
if the difference set of a subset of \(\mathbb{Z}_S\) 
avoids \(h(\mathbb{Z}_S) \setminus \left\{ 0 \right\}\)
where \(h\) is an \(S\)-intersective polynomial,
then there exists a suitable subset of \(\mathbb{Z}_S\) 
whose difference set avoids \(h_m(\mathbb{Z}_S) \setminus \left\{ 0 \right\}\),
where \(h_m\) is an auxiliary polynomial defined in terms of \(h\), 
and it is \(S\)-intersective
having coefficients bounded in terms of those of \(h\).
The construction of \(h_m\) is motivated by the arguments of Lucier
\cite{Lucier}.

In \cref{Sec: Conclusion}, we prove 
\cref{Quantitative S-intersective}.
First we combine \cref{Density increment,Auxiliary avoiding} to prove 
\cref{Iteration lemma}.
For a large positive integer \(N\), we consider
a subset \(A\) of \(\mathcal{S}(N)\)
and an \(S\)-intersective polynomial \(h(x) \in \mathbb{Z}[x]\) 
of degree \(\kappa \geq 2\) such that 
\(h(\mathbb{Z}_S) \cap (A-A) \subseteq \left\{ 0 \right\}\).
\cref{Iteration lemma} yields that there exist 
a sufficiently large positive integer \(N_1\),
a subset \(A' \subseteq \mathcal{S}(N_1)\) 
of density more than that of \(A \subseteq \mathcal{S}(N)\), and
an \(S\)-intersective polynomial \(h'(x) \in \mathbb{Z}[x]\) of degree \(\kappa\)
with bounded coefficients in terms of \(h\)
such that \(h'(\mathbb{Z}_S) \cap (A'-A') \subseteq \left\{ 0 \right\}\).
To prove \cref{Quantitative S-intersective}, 
we show that if \(N\) is sufficiently large,
then \cref{Iteration lemma} can be applied iteratively to produce a 
subset of density more than \(1\), which is not possible.
It follows that 
the density of \(A\) in \(\mathcal{S}(N)\) is 
\(\ll_{\kappa, q, h} 1 / (\log \log N)^\varepsilon\)
for a fixed \(\varepsilon > 0\) depending only on \(\kappa\).
We conclude \cref{Sec: Conclusion} by proving 
\cref{quantitative main} using \cref{Quantitative S-intersective}.

\section{Density increment}
\label{Sec: density increment}
Throughout the article,
given any polynomial \(h(x) = a_0 + a_1 x + \dots + a_d x^d \in \mathbb{Z}[x]\) 
we denote 
\(
  \max 
  \left\{ |a_0|, \dots, |a_d| \right\}
\)
by \(M_h\),
and given any \(\mathbf{x} = (x_1, \dots, x_k) \in [X]^k\),
for some positive integers \(k, X\),
we denote \(x_1 + \dots + x_k\) by \(\sigma(\mathbf{x})\).

Let \(h(x) \in \mathbb{Z}[x]\) be a polynomial of degree \(d\).
Let \(A\) be a subset of \(\mathcal{S}(N)\) and \(f\) denote the balanced function 
\(\mathbf{1}_A - (|A| / |\mathcal{S}(N)|) \mathbf{1}_{\mathcal{S}(N)}\).
The following result yields a polynomial \(h'(x)\) of degree \(d-1\)
such that the correlation between \(f\) and a shift of \(f\) 
by \(h'\) is large, 
provided the correlation between \(f\) 
and a shift of \(f\) by \(h\) is large.

\begin{lemma}[Degree reduction] \label{Degree reduction}
  Let \(\kappa \geq 2\) be an integer,
  \(h(x) \in \mathbb{Z}[x]\) be a polynomial of degree \(d\)
  with positive leading coefficient 
  such that \(2 \leq d \leq \kappa\).
  Let \(\delta_0 \in (0,1], \eta > 0\) be real numbers,
  \(X_1 \geq X_2 \geq 4 \delta_0/\eta^2\) and 
  \(N \gg_{\kappa} \max\left\{ M_h^2 X_1^{2 \kappa}, (\delta_0 / \eta^2)^2 \right\}\) 
  be positive integers.
  Let \(A\) be a subset of \(\mathcal{S}(N)\) 
  of density \(\delta \in [\delta_0, 2\delta_0]\) and
  \(f\) denote the balanced function 
  \(\mathbf{1}_A - \delta \mathbf{1}_{\mathcal{S}(N)}\).
  If
  \[
    \left|  
      \E_{n \in \mathcal{S}(N)} 
      \E_{x \in \mathcal{S}(X_1)} 
      \E_{\mathbf{x} \in [X_2]^{d - 1}} 
      f(n)
      f(n + h(x + \sigma(\mathbf{x})))
    \right|
    \geq 
    \eta
  \]
  holds,
  then there exists a polynomial \(h'(x) \in \mathbb{Z}[x]\) of degree \(d - 1\)
  with positive leading coefficient
  and 
  \(M_{h'} \ll_{\kappa} M_h X_2^\kappa\)
  such that 
  \[
    \left|  
      \E_{n \in \mathcal{S}(N)} 
      \E_{x \in \mathcal{S}(X_1)} 
      \E_{\mathbf{x} \in [X_2]^{d - 2}} 
      f(n) 
      f(n + h'(x + \sigma(\mathbf{x})))
    \right|
    \geq 
    \frac{\eta^2}{8 \delta_0}
  \]
  holds.
\end{lemma}

\begin{proof}
  Write \(h(x) = a_0 + a_1 x + \dots + a_d x^d\) where \(a_d \geq 1\).
  Suppose that
  \begin{equation*} 
    \left|  
      \E_{n \in \mathcal{S}(N)} 
      \E_{x \in \mathcal{S}(X_1)} 
      \E_{\mathbf{x} \in [X_2]^{d - 1}} 
      f(n)
      f(n + h(x + \sigma(\mathbf{x})))
    \right|
    \geq 
    \eta.
  \end{equation*}
  The Cauchy--Schwarz inequality and the bound 
  \(\E_{n \in \mathcal{S}(N)} f(n)^2 \leq \delta\) imply that
  \begin{align*}
    &
    \left( 
    \E_{n \in \mathcal{S}(N)} 
    \E_{x \in \mathcal{S}(X_1)} 
    \E_{\mathbf{x} \in [X_2]^{d - 2}} 
    f(n)
    \E_{y \in [X_2]} 
    f(n + h(x + \sigma(\mathbf{x}) + y))
    \right)^2 \\
    &\leq 
    \left(  
      \E_{n \in \mathcal{S}(N)} 
      f(n)^2
    \right) 
    \left(
      \E_{n \in \mathcal{S}(N)} 
      \E_{x \in \mathcal{S}(X_1)} 
      \E_{\mathbf{x} \in [X_2]^{d - 2}} 
      \left(  
      \E_{y \in [X_2]} 
      f(n + h(x + \sigma(\mathbf{x}) + y))
      \right)^2
    \right) \\
    &\leq 
    \delta
    \E_{n \in \mathcal{S}(N)} 
    \E_{x \in \mathcal{S}(X_1)} 
    \E_{\mathbf{x} \in [X_2]^{d - 2}} 
    \left(  
    \E_{y \in [X_2]} 
    f(n + h(x + \sigma(\mathbf{x}) + y))
    \right)^2  .
  \end{align*}
  Therefore, 
  \begin{multline*}
    \E_{\substack{n \in \mathcal{S}(N) \\ x \in \mathcal{S}(X_1)}}
    \E_{\mathbf{x} \in [X_2]^{d - 2}} 
    \E_{y, y' \in [X_2]} 
    f(n + h(x + \sigma(\mathbf{x}) + y))
    f(n + h(x + \sigma(\mathbf{x}) + y')) 
    \geq 
    \frac{\eta^2}{\delta}
    \geq 
    \frac{\eta^2}{2\delta_0}.
  \end{multline*}
  Since the function \(f\) is \(1\)-bounded, given any 
  \(n \in \mathcal{S}(N)\), \(x \in \mathcal{S}(X_1)\) and 
  \(\mathbf{x} \in [X_2]^{d - 2}\) we have 
  \begin{multline*}
    \sum_{y, y' \in [X_2]} 
    f(n + h(x + \sigma(\mathbf{x}) + y))
    f(n + h(x + \sigma(\mathbf{x}) + y')) \\
    \leq
    \sum_{\substack{y, y' \in [X_2] \\ y \neq y'}} 
    f(n + h(x + \sigma(\mathbf{x}) + y))
    f(n + h(x + \sigma(\mathbf{x}) + y')) 
    +
    X_2.
  \end{multline*}
  Thus, \(X_2 \geq 4 \delta_0/\eta^2\) implies that 
  \begin{align*}
    \E_{\substack{y, y' \in [X_2] \\ y \neq y'}} 
    \E_{\substack{n \in \mathcal{S}(N) \\ x \in \mathcal{S}(X_1)}}
    \E_{\mathbf{x} \in [X_2]^{d - 2}} 
    f(n + h(x + \sigma(\mathbf{x}) + y))
    f(n + h(x + \sigma(\mathbf{x}) + y')) 
    \geq
    \frac{\eta^2}{4 \delta_0}.
  \end{align*}
  By the pigeonhole principle, there exist 
  \(y, y' \in [X_2]\) with \(y > y'\) such that
  \[
    \frac{\eta^2}{4 \delta_0}
    \leq 
    \E_{n \in \mathcal{S}(N)} 
    \E_{x \in \mathcal{S}(X_1)} 
    \E_{\mathbf{x} \in [X_2]^{d - 2}} 
    f(n + h(x + \sigma(\mathbf{x}) + y))
    f(n + h(x + \sigma(\mathbf{x}) + y')).
  \]
  Note that \(X_1 \geq X_2\) and \(N \geq (4 M_h (\kappa X_1)^\kappa )^2\) 
  imply that given any \(x \in \mathcal{S}(X_1)\) and
  \(\mathbf{x} \in [X_2]^{d - 2}\) we have 
  \(|h(x + \sigma(\mathbf{x}) + y')| \in \mathcal{S}(N^{1/2})\),
  and hence,
  \begin{align*}
    &
    \sum_{n \in \mathcal{S}(N)} 
    f(n + h(x + \sigma(\mathbf{x}) + y))
    f(n + h(x + \sigma(\mathbf{x}) + y')) \\
    &
    \leq
    \sum_{n \in \mathcal{S}(N)} 
    f(n) 
    f(n + h(x + \sigma(\mathbf{x}) + y) - h(x + \sigma(\mathbf{x}) + y'))
    +
    \sum_{n \in \mathcal{S}(N) \setminus 
    (\mathcal{S}(N) + h(x + \sigma(\mathbf{x}) + y'))} 
    1 \\
    &
    \leq
    \sum_{n \in \mathcal{S}(N)} 
    f(n) 
    f(n + h(x + \sigma(\mathbf{x}) + y) - h(x + \sigma(\mathbf{x}) + y'))
    + N^{1/2} q^{N}.
  \end{align*}
  Thus, for \(N \geq (8 \delta_0 / \eta^2)^2\) we obtain that 
  \begin{align*}
    \E_{\substack{n \in \mathcal{S}(N) \\ x \in \mathcal{S}(X_1)}}
    f(n) 
    \E_{\mathbf{x} \in [X_2]^{d - 2}} 
    f(n + h(x + \sigma(\mathbf{x}) + y) - h(x + \sigma(\mathbf{x}) + y'))
    \geq 
    \frac{\eta^2}{8 \delta_0}.
  \end{align*}
  Note that for any \(z \in \mathbb{R}\) we have 
  \begin{align*}
    h(z + y) - h(z + y') 
    =
    \sum_{i=0}^{d} a_i 
    \sum_{j=0}^{i}
    \binom{i}{j} z^j 
    \left( y^{i-j} - y'^{i-j} \right)
    =
    \sum_{j=0}^{d-1} z^j 
    \sum_{i=j+1}^{d} a_i 
    \binom{i}{j} 
    \left( y^{i-j} - y'^{i-j} \right).
  \end{align*}
  Write \(h'(x) = b_0 + b_1 x + \dots + b_{d-1} x^{d-1}\),
  where 
  \[
    b_j = 
    \sum_{i=j+1}^{d} a_i 
    \binom{i}{j} 
    \left( y^{i-j} - y'^{i-j} \right)
  \]
  for all \(0 \leq j \leq d - 1\).
  Note that the polynomial \(h'(x)\) is of degree \(d-1\)
  with positive leading coefficient and 
  each coefficient of \(h'(x)\) has absolute value at most 
  \(M_h (2 X_2)^\kappa\),
  and
  \[
    \left|  
      \E_{n \in \mathcal{S}(N)} 
      \E_{x \in \mathcal{S}(X_1)} 
      \E_{\mathbf{x} \in [X_2]^{d - 2}} 
      f(n) 
      f(n + h'(x + \sigma(\mathbf{x})))
    \right|
    \geq 
    \frac{\eta^2}{8 \delta_0}
  \]
  holds.  
  This proves the result.
\end{proof}

Let \(h(x) \in \mathbb{Z}[x]\) be a polynomial of degree at least \(2\)
such that the correlation between the balanced function \(f\) 
of \(A \subseteq \mathcal{S}(N)\)
and a shift of \(f\) by \(h\) is large.
A recursive application of the above result yields that 
the correlation between \(f\) and a shift of \(f\) 
by a linear polynomial is large.

\begin{corollary}[Linearizarion] \label{Linearization}
  Let \(\delta_0 \in (0,1]\), and let \(h(x) \in \mathbb{Z}[x]\) 
  be a polynomial of degree \(\kappa \geq 2\)
  with positive leading coefficient.
  Let 
  \(X_1 \geq X_2 \gg_{\kappa} \delta_0^{-2^\kappa}\) and 
  \(N \gg_{\kappa} \delta_0^{- 2^{\kappa+1}} M_{h}^2 X_1^{2 \kappa} X_2^{2 \kappa^2}\)
  be positive integers, and
  \(A\) be a subset of \(\mathcal{S}(N)\) of density \(\delta \in [\delta_0, 2\delta_0]\).
  Suppose that \(f\) denotes the balanced function of \(A\), and   
  \[
    \left|  
      \E_{n \in \mathcal{S}(N)} 
      \E_{x \in \mathcal{S}(X_1)} 
      \E_{\mathbf{x} \in [X_2]^{\kappa - 1}} 
      f(n)
      f(n + h(x + \sigma(\mathbf{x})))
    \right|
    \geq 
    \frac{\delta_0^2}{2}
  \]
  holds.
  Then there exist integers 
  \(1 \leq \alpha \ll_{\kappa} M_h X_2^{\kappa^2}\) and 
  \(\beta \ll_{\kappa} M_h X_2^{\kappa^2}\) 
  such that 
  \[
    \left|  
      \E_{n \in \mathcal{S}(N)} 
      \E_{x \in \mathcal{S}(X_1)} 
      f(n) 
      f(n + \alpha x + \beta)
    \right|
    \geq 
    \frac{\delta_0^{2^{\kappa-1} + 1}}{2^{2^{\kappa + 1} - 3}}
  \]
  holds.
\end{corollary}

\begin{proof}
  For any \(0 \leq i \leq \kappa - 2\), 
  a real number \(\eta_i > 0\), and
  a polynomial \(h_i(x) \in \mathbb{Z}[x]\)
  of degree \(\kappa - i\)
  with positive leading coefficient, 
  \cref{Degree reduction} implies that 
  if \(X_1 \geq X_2 \geq 4 \delta_0/\eta_i^2\) and 
  \(N \gg_{\kappa} \max\left\{ M_{h_i}^2 X_1^{2 \kappa}, (\delta_0 / \eta_i^2)^2 \right\}\), 
  and   
  \[
    \left|  
      \E_{n \in \mathcal{S}(N)} 
      \E_{x \in \mathcal{S}(X_1)} 
      \E_{\mathbf{x} \in [X_2]^{\kappa - i - 1}} 
      f(n)
      f(n + h_i(x + \sigma(\mathbf{x})))
    \right|
    \geq 
    \eta_i
  \]
  hold, then 
  there exists a polynomial \(h_{i+1}(x) \in \mathbb{Z}[x]\) of degree \(\kappa - i - 1\)
  with positive leading coefficient
  and 
  \(M_{h_{i+1}} \ll_{\kappa} M_{h_i} X_2^{\kappa}\)
  such that 
  \[
    \left|  
      \E_{n \in \mathcal{S}(N)} 
      \E_{x \in \mathcal{S}(X_1)} 
      \E_{\mathbf{x} \in [X_2]^{\kappa - i - 2}} 
      f(n) 
      f(n + h_{i+1}(x + \sigma(\mathbf{x})))
    \right|
    \geq 
    \frac{\eta_i^2}{8 \delta_0}
  \]
  holds.

  Write \(\eta = \delta_0^2/2\).
  Since \(X_2 \geq 4 \delta_0/\eta^2\) and 
  \(N \gg_{\kappa} \max\left\{ M_h^2 X_1^{2 \kappa}, (\delta_0 / \eta^2)^2 \right\}\), 
  \cref{Degree reduction} implies that 
  there exists a polynomial \(h_1(x) \in \mathbb{Z}[x]\) of degree \(\kappa - 1\)
  with positive leading coefficient
  and 
  \(M_{h_1} \ll_{\kappa} M_h X_2^\kappa\)
  such that 
  \[
    \left|  
      \E_{n \in \mathcal{S}(N)} 
      \E_{x \in \mathcal{S}(X_1)} 
      \E_{\mathbf{x} \in [X_2]^{\kappa - 2}} 
      f(n) 
      f(n + h_1(x + \sigma(\mathbf{x})))
    \right|
    \geq 
    \frac{\eta^2}{8 \delta_0}
  \]
  holds.
  Take \(\eta_1 = \eta^2 / 8\delta_0\) and define
  \(\eta_{i+1} = \eta_i^2 / 8\delta_0\) for all \(1 \leq i \leq \kappa - 2\).
  Assume that we can apply \cref{Degree reduction} recursively \(\kappa-2\) times.
  Then there exist polynomials \(h_2(x), h_3(x), \dots, h_{\kappa-1}(x) \in \mathbb{Z}[x]\) 
  of degrees \(\kappa-2, \kappa-3, \dots, 1\) respectively,
  with positive leading coefficients,
  satisfying
  \(M_{h_{i+1}} \ll_{\kappa} M_{h_{i}} X_2^{\kappa}\)
  and 
  \[
    \left|  
      \E_{n \in \mathcal{S}(N)} 
      \E_{x \in \mathcal{S}(X_1)} 
      \E_{\mathbf{x} \in [X_2]^{\kappa - i - 2}} 
      f(n) 
      f(n + h_{i+1}(x + \sigma(\mathbf{x})))
    \right|
    \geq 
    \frac{\eta_i^2}{8 \delta_0}
    =
    \frac{\delta_0^{2^{i+1} + 1}}{2^{2^{i+3} - 3}}
  \]
  for all \(1 \leq i \leq \kappa - 2\).

  To show that \cref{Degree reduction} can be applied recursively \(\kappa - 2\) times
  it is sufficient to prove that 
  \(X_2 \geq 4 \delta_0/\eta_i^2\) and 
  \(N \gg_{\kappa} \max\left\{ M_{h_i}^2 X_1^{2 \kappa}, (\delta_0 / \eta_i^2)^2 \right\}\)
  for all \(1 \leq i \leq \kappa-2\).
  Let \(1 \leq i \leq \kappa-2\) be any integer.
  Note that 
  \[
    \frac{8 \delta_0}{\eta_i^2} 
    =
    \frac{2^{2^{i+3} - 3}}{\delta_0^{2^{i+1} + 1}}
    \leq 
    \frac{2^{2^{\kappa + 1}}}{\delta_0^{2^{\kappa}}}    ,
  \]
  holds, and hence, \(X_2 \gg_{\kappa} \delta_0^{-2^\kappa}\) implies that
  \(X_2 \geq 4 \delta_0/\eta_i^2\).
  Note that \(M_{h_1} \ll_{\kappa} M_h X_2^\kappa\) and 
  \(M_{h_{i}} \ll_{\kappa} M_{h_{i-1}} X_2^{\kappa}\) for all \(2 \leq i \leq \kappa - 2\)
  implies that 
  \[
    M_{h_{i}} 
    \ll_{\kappa}
    M_{h} X_2^{i \kappa}
    \leq
    M_h X_2^{\kappa^2}
  \]
  holds.
  Therefore,  
  \(N \gg_{\kappa} \delta_0^{- 2^{\kappa+1}} M_{h}^2 X_1^{2 \kappa} X_2^{2 \kappa^2}\) 
  implies that
  \[
    N \gg_{\kappa} \max\left\{ M_{h_i}^2 X_1^{2 \kappa}, (\delta_0 / \eta_i^2)^2 \right\}
  \]
  holds.
  Also, note that \(M_{h_{\kappa-1}} \ll_{\kappa} M_h X_2^{\kappa^2}\) holds.
  This concludes the proof.
\end{proof}

Let \(h(x) \in \mathbb{Z}[x]\) be a polynomial and
\(A\) be a subset of \(\mathcal{S}(N)\).
We prove the following density increment result using \cref{Linearization}.
It shows that if the difference set \(A-A\)
avoids \(h(x)\) for every \(x \in \mathbb{Z}_S\) with \(h(x) \neq 0\), 
then there exists a sufficiently long finite progression 
in \(\mathbb{Z}_S\) on which the density of \(A\) is sufficiently larger 
than that of \(A\) in \(\mathcal{S}(N)\).

\begin{lemma}[Density increment] \label{Density increment}
  Let \(h(x) \in \mathbb{Z}[x]\) be a polynomial of degree \(\kappa \geq 2\)
  and \(\delta_0 \in (0,1]\).
  Let \(X_1 \geq X_2 \gg_{\kappa} \delta_0^{-2^\kappa}\) and 
  \(N \gg_{\kappa} \delta_0^{- 2^{\kappa+1}} M_{h}^2 X_1^{2 \kappa} X_2^{2 \kappa^2}\)
  be positive integers,
  and let \(A\) be a subset of \(\mathcal{S}(N)\) 
  of density \(\delta \in [\delta_0, 2\delta_0]\)
  with \(h(\mathbb{Z}_S) \cap (A-A) \subseteq \left\{ 0 \right\}\).
  Then there exist elements \(n \in \mathbb{Z}_S\) and a positive integer
  \(\alpha \ll_\kappa M_h X_2^{\kappa^2}\) such that the density of 
  \(A\) in \(n + \alpha \mathcal{S}(X_1)\)
  is at least \(\delta_0 + \frac{\delta_0^{2^{\kappa-1}+1}}{2^{2^{\kappa + 1}}}\).
\end{lemma}

\begin{proof}
  Write 
  \(
    f =
    \mathbf{1}_A -
    \delta
    \mathbf{1}_{\mathcal{S}(N)}.
  \)
  Without loss of generality, assume that the leading coefficient of \(h\)
  is positive, and observe that
  \begin{align*}
    \E_{n \in \mathcal{S}(N)} 
    \E_{x \in \mathcal{S}(X_1)} 
    \E_{\mathbf{x} \in [X_2]^{\kappa - 1}} 
    \mathbf{1}_A (n)
    \mathbf{1}_A (n + h(x + \sigma(\mathbf{x})))
    &
    \leq   
    \frac{\kappa}{|\mathcal{S}(X_1)|}
    \leq 
    \frac{\delta_0^2}{4}
  \end{align*}
  holds for \(X_1 \geq 4 \kappa/ \delta_0^2\).
  Note that for every \(x \in \mathcal{S}(X_1)\) 
  and \(x_1, \dots, x_{\kappa - 1} \in [X_2]\)
  we have \(|h(x + \sigma(\mathbf{x}))| \leq 2 M_h (\kappa X_1)^\kappa\).
  Since \(N \gg_{\kappa} (M_h X_1^{\kappa})^2\), we have
  \begin{align*}
    &
    \E_{n \in \mathcal{S}(N)} 
    \E_{x \in \mathcal{S}(X_1)} 
    \E_{\mathbf{x} \in [X_2]^{\kappa - 1}} 
    \delta
    \mathbf{1}_{\mathcal{S}(N)} (n)
    \mathbf{1}_A (n + h(x + \sigma(\mathbf{x})))\\
    &
    =
    \delta
    \E_{n \in \mathcal{S}(N)} 
    \E_{x \in \mathcal{S}(X_1)} 
    \E_{\mathbf{x} \in [X_2]^{\kappa - 1}} 
    \mathbf{1}_{A - h(x + \sigma(\mathbf{x}))} (n)\\
    &
    \geq
    \frac{\delta}{|\mathcal{S}(N)|}
    \sum_{n \in \mathcal{S}(N) \cap (N^{1/2}, N - N^{1/2}]} 
    \mathbf{1}_{A} (n)\\
    & 
    \geq
    \frac{\delta}{|\mathcal{S}(N)|}
    \left( |A| - 2 N^{1/2} q^N \right)\\
    & 
    \geq
    \delta^2- \frac{2}{N^{1/2}} \\
    &
    \geq
    \frac{7}{8} \delta^2.
  \end{align*}
  Similarly,
  \[
    \E_{n \in \mathcal{S}(N)} 
    \E_{x \in \mathcal{S}(X_1)} 
    \E_{\mathbf{x} \in [X_2]^{\kappa - 1}} 
    \mathbf{1}_A (n)
    \delta
    \mathbf{1}_{\mathcal{S}(N)}(n + h(x + \sigma(\mathbf{x})))
    \geq
    \frac{7}{8} \delta^2
  \]
  holds.
  Therefore, we obtain 
  \begin{equation*} 
    \E_{n \in \mathcal{S}(N)} 
    \E_{x \in \mathcal{S}(X_1)} 
    \E_{\mathbf{x} \in [X_2]^{\kappa - 1}} 
    f(n)
    f(n + h(x + \sigma(\mathbf{x})))
    \leq 
    - \frac{\delta^2}{2},
  \end{equation*}
  and hence, 
  \begin{equation} \label{first correlation}
    \left|  
      \E_{n \in \mathcal{S}(N)} 
      \E_{x \in \mathcal{S}(X_1)} 
      \E_{\mathbf{x} \in [X_2]^{\kappa - 1}} 
      f(n)
      f(n + h(x + \sigma(\mathbf{x})))
    \right|
    \geq 
    \frac{\delta_0^2}{2}.
  \end{equation}
  \cref{Linearization} implies that there exist integers 
  \(1 \leq \alpha \ll_{\kappa} M_h X_2^{\kappa^2}\) and 
  \(\beta \ll_{\kappa} M_h X_2^{\kappa^2}\) 
  such that
  \[
    \left|  
      \E_{n \in \mathcal{S}(N)} 
      \E_{x \in \mathcal{S}(X_1)} 
      f(n) 
      f(n + \alpha x + \beta)
    \right|
    \geq 
    \frac{\delta_0^{2^{\kappa-1}+1}}{2^{2^{\kappa + 1}-3}}
  \]
  holds. 
  Write \(\eta_0 = \frac{\delta_0^{2^{\kappa-1}+1}}{2^{2^{\kappa + 1}-3}}\) and
  using the triangle inequality note that 
  \[  
    \E_{n \in \mathcal{S}(N)} 
    \left|
      \E_{x \in \mathcal{S}(X_1)} 
      f(n + \alpha x + \beta)
    \right|
    \geq 
    \eta_0.
  \]
  Given any \(x \in \mathcal{S}(X_1)\) we have 
  \begin{align*}
    \sum_{n \in \mathcal{S}(N)} 
    f(n + \alpha x + \beta)
    &
    =
    \sum_{n \in \mathcal{S}(N) - \alpha x - \beta} 
    f(n + \alpha x + \beta) 
    -
    \sum_{n \in  (\mathcal{S}(N) - \alpha x - \beta) \setminus \mathcal{S}(N)} 
    f(n + \alpha x + \beta) \\
    & \quad
    +
    \sum_{n \in \mathcal{S}(N) \setminus (\mathcal{S}(N) - \alpha x - \beta)} 
    f(n + \alpha x + \beta) \\
    &
    \geq 
    -
    (\alpha X_1 + |\beta|) q^N.
  \end{align*}
  For \(N \gg_{\kappa} (M_h X_1 X_2^{\kappa^2})^2\) this implies that 
  \[
    \E_{n \in \mathcal{S}(N)} 
    \E_{x \in \mathcal{S}(X_1)} 
    f(n + \alpha x + \beta) 
    \geq 
    - \frac{\eta_0}{2}.
  \]
  Therefore, we obtain that 
  \[
    \E_{n \in \mathcal{S}(N)} 
    \max 
    \left\{  
      \E_{x \in \mathcal{S}(X_1)} 
      f(n + \alpha x + \beta),
      0
    \right\}
    \geq 
    \frac{\eta_0}{4}.
  \]
  Note that
  \begin{align*}
    &
    \sum_{n \in \mathcal{S}(N)} 
    \max 
    \left\{  
      \E_{x \in \mathcal{S}(X_1)} 
      f(n + \alpha x + \beta),
      0
    \right\}\\
    &\leq
    \sum_{n \in \mathcal{S}(N) \cap (|\beta|, N - \alpha X_1 - |\beta|]} 
    \max 
    \left\{  
      \E_{x \in \mathcal{S}(X_1)} 
      f(n + \alpha x + \beta),
      0
    \right\} + 
    2(\alpha X_1 + |\beta|).
  \end{align*}
  This yields that 
  \[
    \E_{n \in \mathcal{S}(N) \cap (|\beta|, N - \alpha X_1 - |\beta|]} 
    \max 
    \left\{  
      \E_{x \in \mathcal{S}(X_1)} 
      f(n + \alpha x + \beta),
      0
    \right\}
    \geq 
    \frac{\eta_0}{8}.
  \]
  The pigeonhole principle implies that
  there exists \(n \in \mathbb{Z}_S\) such that the progression
  \[
    P = \left\{ n + \alpha x : x \in \mathcal{S}(X_1) \right\}
  \]
  is contained in \(\mathcal{S}(N)\)
  and
  \[
    \E_{x \in \mathcal{S}(X_1)} 
    f(n + \alpha x)
    \geq 
    \frac{\eta_0}{8}.
  \]
  This implies that
  \[
    \frac{|A \cap P|}{|P|}
    \geq
    \delta + 
    \frac{\eta_0}{8}.
  \]
  It proves the result.
\end{proof}

\section{\(S\)-intersective polynomials}
\label{Sec: Intersective polynomials}

A polynomial with integer coefficients is said to be an \emph{intersective polynomial}
if it admits a root modulo every positive integer.
As an extension of this notion, 
for given finite subset \(S\) of the primes
we define \(S\)-intersective polynomials as follows.

\begin{definition}[\(S\)-intersective polynomial]
  A polynomial \(h(x) \in \mathbb{Z}[x]\) is said to be \emph{\(S\)-intersective}
  if there exists a root of \(h(x)\) modulo \(m\)
  for every positive integer \(m\) satisfying 
  \((m, q) = 1\).
\end{definition}
An application of the Chinese remainder theorem and 
the pigeonhole principle implies that 
a polynomial \(h(x) \in \mathbb{Z}[x]\) is intersective
if and only if 
there exists a root of \(h(x)\) in the ring of \(p\)-adic integers
for every prime \(p\), 
see \cite[p. 105]{NeukirchANT} for instance.
Using similar arguments, we observe that the following holds.

\begin{lemma} \label{S-intersective eqivalence}
  A polynomial \(h(x) \in \mathbb{Z}[x]\) is \(S\)-intersective
  if and only if 
  for every prime \(p \notin S\), the polynomial \(h(x)\)
  admits a root in the ring of \(p\)-adic integers.
\end{lemma}

Motivated by the arguments of Lucier \cite{Lucier},
we obtain the following result with the help of \cref{S-intersective eqivalence}.
Given an \(S\)-intersective polynomial,
it yields that there exists another \(S\)-intersective polynomial of the same degree
with certain properties.

\begin{lemma} \label{auxiliary intersective}
  Let \(h(x) \in \mathbb{Z}[x]\) be an \(S\)-intersective polynomial 
  of degree \(\kappa \geq 1\) and
  \(m\) be a positive integer with \((m,q) = 1\).
  There exists a positive integer \(r_m \leq m\) such that 
  \(h(r_m) \equiv 0 \pmod {m}\), the polynomial
  \[
    h_m(x) = \frac{h(mx + r_m)}{m}
  \]
  is of degree \(\kappa\)
  having integer coefficients with \(M_{h_m} \leq (2m)^\kappa M_h\), and
  \(h_m(x)\) is an \(S\)-intersective polynomial.
\end{lemma}

\begin{proof}
  Write \(h(x) = a_0 + a_1 x + \dots + a_\kappa x^\kappa\),
  and for every prime \(p\) lying outside \(S\) 
  let \(\{s_{p,j}\}_{j \in \mathbb{N}}\) denote a root 
  of \(h(x)\) in the ring of \(p\)-adic integers.
  Write \(m = p_1^{v_1} \cdots p_r^{v_r}\) where \(v_i \geq 1\) for all \(i\).
  The Chinese remainder theorem implies that there exists 
  a positive integer \(r_m \leq m\) such that 
  \(r_m\) maps to \(s_{p_i,j}\) under the projection map modulo \(p_i^j\)
  for all \(1 \leq i \leq r\) and \(1 \leq j \leq v_i\), and hence,
  \[
    h(r_m) \equiv 0 \pmod {m}.
  \]
  Note that 
  \begin{align*}
    h(mx + r_m) 
    &=
    \sum_{i=0}^{\kappa} a_i (mx + r_m)^i \\
    &=
    \sum_{i=0}^{\kappa} a_i 
    \sum_{j=0}^{i} \binom{i}{j} m^j x^j r_m^{i-j} \\
    &=
    \sum_{j=0}^{\kappa} 
    \sum_{i=j}^{\kappa} a_i 
    \binom{i}{j} 
    r_m^{i-j} m^j x^j \\
    &=
    h(r_m) + 
    \sum_{j=1}^{\kappa} 
    \sum_{i=j}^{\kappa} a_i 
    \binom{i}{j} 
    r_m^{i-j} m^j x^j .
  \end{align*}
  Therefore, the polynomial \(h_m(x)\) has integer coefficients
  with \(M_{h_m} \leq (2m)^\kappa M_h\).

  Now we show that \(h_m(x)\) is \(S\)-intersective.
  \cref{S-intersective eqivalence} implies that 
  it is sufficient to prove that 
  the polynomial \(h_m(x)\) admits a root in the ring of \(p\)-adic integers
  for every prime \(p\) lying outside \(S\).
  Let \(p\) be any prime not lying in \(S\), and 
  let \(\{s_j\}_{j \in \mathbb{N}}\) be a sequence of the integers such that 
  \(s_j\) maps to \(s_{p,j}\) under the projection map modulo \(p^j\)
  for every \(j \geq 1\).

  Let us assume that \(p\) does not divide \(m\).
  Then for every \(j \geq 1\) 
  there exists an integer \(x_j\) such that 
  \(m x_j \equiv 1 \pmod {p^j}\).
  Given any \(j \geq 1\) write \(z_j = x_j(s_j - r_m)\).
  Note that 
  \[
    m z_j + r_m = m x_j (s_j - r_m) + r_m \equiv s_j \pmod {p^j},
  \]
  and hence, 
  \[
    h_m(z_j) \equiv 0 \pmod {p^j}
  \]
  for all \(j \geq 1\).
  Therefore, \(\{\overline{z}_j\}_{j \in \mathbb{N}}\) is a root of \(h_m(x)\)
  in the ring of \(p\)-adic integers, 
  where \(\overline{z}_j\) is the image of \(z_j\)
  under the projection map modulo \(p^j\) for every \(j \geq 1\).

  Now assume that \(p\) divides \(m\) and
  write \(m = m' p^v\) such that \((p,m') = 1\). 
  Note that
  \(s_{v+j} \equiv r_m \pmod {p^v}\) for all \(j \geq 1\).
  Therefore, for every \(j \geq 1\)
  there exist integers \(x_j, y_j\) such that  
  \[
    s_{v+j} = x_j p^v + r_m,
    \quad
    \text{and}
    \quad
    m' y_j \equiv x_j \pmod {p^{v+j}}.
  \]
  Observe that 
  \[
    m y_j + r_m =
    m' p^v y_j +r_m 
    \equiv
    s_{v+j} \pmod {p^{v+j}},
  \]
  and hence, 
  \[
    h(m y_j + r_m) \equiv h(s_{v+j}) \equiv 0 \pmod {p^{v+j}}.
  \]
  This implies that 
  \(
    h_m(y_j) \equiv 0 \pmod {p^{j}}
  \)
  holds for every \(j \geq 1\).
  Given any \(j \geq 1\), using
  \(
    s_{v+j+1} \equiv s_{v+j} \pmod {p^{v+j}}
  \)
  we obtain that 
  \(
    p^v x_{j+1} \equiv p^v x_j \pmod {p^{v+j}}
  \)
  holds, and hence,
  \[
    y_{j+1} \equiv y_j \pmod{p^j}.
  \]
  Let \(\overline{y}_j\) denote the image of \(y_j\)
  in \(\mathbb{Z}/ p^j \mathbb{Z}\) 
  under the projection map modulo \(p^j\) for every \(j \geq 1\).
  Then \(\{\overline{y}_j\}_{j \in \mathbb{N}}\) is a root of \(h_m(x)\)
  in the ring of \(p\)-adic integers.
\end{proof}

We prove the following result using \cref{auxiliary intersective}.
Given any positive integer \(m\) with \((m,q) = 1\), and
an \(S\)-intersective polynomial which does not take any nonzero value
from the difference set of a given subset of \(\mathbb{Z}_S\),
\cref{Auxiliary avoiding} yields that
there exists an \(S\)-intersective polynomial of the same degree
and a subset of \(\mathbb{Z}_S\) whose
difference set avoids its nonzero values.

\begin{lemma} \label{Auxiliary avoiding}
  Let \(h(x) \in \mathbb{Z}[x]\) be an 
  \(S\)-intersective polynomial of degree \(\kappa \geq 1\) and 
  \(A\) be a subset of \(\mathbb{Z}_S\) such that 
  \[
    h(\mathbb{Z}_S) \cap (A-A) \subseteq \{0\}.
  \]
  Let \(m\) be a positive integer with \((m,q) = 1\).
  Then there exists an \(S\)-intersective polynomial \(h_m(x) \in \mathbb{Z}[x]\)
  of degree \(\kappa\) with \(M_{h_m} \leq (2m)^\kappa M_h\)
  such that given any \(n \in \mathbb{Z}_S\) and
  any subset \(B\) of
  \(
    \left\{  
      x \in \mathbb{Z}_S : n + m x \in A
    \right\},
  \)
  we have 
  \[
    h_m(\mathbb{Z}_S) \cap (B - B) \subseteq \{0\}.
  \]
\end{lemma}

\begin{proof}
  \cref{auxiliary intersective} implies that 
  there exists a positive integer \(r_m \leq m\) such that 
  the polynomial
  \[
    h_m(x) = \frac{h(mx + r_m)}{m} \in \mathbb{Z}[x]
  \]
  is \(S\)-intersective of degree \(\kappa\) with \(M_{h_m} \leq (2m)^\kappa M_h\).
  Assume that there exist an element \(n \in \mathbb{Z}_S\) and a set
  \[
    B \subseteq 
    \left\{  
      x \in \mathbb{Z}_S : n + m x \in A
    \right\}
  \]
  such that there exist distinct elements \(x_1, x_2\) in \(B\)
  satisfying 
  \[
    x_1 - x_2 = h_m(x)
  \]
  for some \(x \in \mathbb{Z}_S\).
  This implies that the elements \(n + m x_1\) and \(n + m x_2\)
  lie in \(A\), and
  \begin{align*}
    (n + m x_1) - (n + m x_2)
    =
    m (x_1 - x_2)
    =
    h(mx + r_m)
    \neq
    0.
  \end{align*}
  This is a contradiction to our hypothesis.
\end{proof}

\section{Proof of the main result}
\label{Sec: Conclusion}

The following result is proved by
combining \cref{Density increment,Auxiliary avoiding}.
Given any \(S\)-intersective polynomial \(h(x) \in \mathbb{Z}[x]\),
a sufficiently large positive integer \(N\) and a subset \(A\) of 
\(\mathcal{S}(N)\) such that 
the difference set \(A-A\) avoids \(h(\mathbb{Z}_S) \setminus \{0\}\),
\cref{Iteration lemma} yields the following.
There exists an \(S\)-intersective polynomial \(h'(x) \in \mathbb{Z}[x]\),
a sufficiently large positive integer \(N_1\) and
a subset \(A'\) of \(\mathcal{S}(N_1)\) of increased density such that 
the difference set \(A' - A'\) avoids \(h'(\mathbb{Z}_S) \setminus \{0\}\).

\begin{lemma} \label{Iteration lemma}
  Let \(h(x) \in \mathbb{Z}[x]\) be an \(S\)-intersective polynomial 
  of degree \(\kappa \geq 2\), \(\delta_0 \in (0,1]\),
  and \(r \geq 4\) be an integer.
  Let \(N \gg_\kappa \delta_0^{- 2^{\kappa + 3} \kappa^r q} M_h^{8 \kappa}\)
  be a positive integer
  and \(A\) be a subset of \(\mathcal{S}(N)\) 
  of density \(\delta \in [\delta_0, 2\delta_0]\)
  with \(h(\mathbb{Z}_S) \cap (A-A) \subseteq \left\{ 0 \right\}\).
  Then there exist 
  positive constants \(c,C\) depending only on \(\kappa\) 
  such that the following holds.
  There exist 
  an \(S\)-intersective polynomial \(h'(x) \in \mathbb{Z}[x]\) 
  of degree \(\kappa\) with 
  \(M_{h'} \ll_{\kappa, q} M_h^{4 \kappa q} N^{1 / 4\kappa^{r-3}}\),
  an integer \(N^{1/8\kappa} \leq N_1 \leq 2 N^{1/8\kappa}\) and a subset 
  \(A'\) of \(\mathcal{S}(N_1)\)
  of density \(\delta' \in [\delta_1, 2 \delta_1]\)
  where \(\delta_1 = \delta_0 + c \delta_0^C\) such that 
  \(
    h'(\mathbb{Z}_S) \cap (A' - A') \subseteq \left\{ 0 \right\}
  \)
  holds.
\end{lemma}

\begin{proof}
  Let \(X_1 = \lfloor 2 N^{1/8\kappa} \rfloor\) and 
  \(X_2 = \lfloor N^{1/ 8 \kappa^r q} \rfloor\) and note that 
  \(X_1 \geq X_2 \gg_{\kappa} \delta_0^{-2^\kappa}\) and 
  \(N \gg_{\kappa} \delta_0^{- 2^{\kappa+1}} M_{h}^2 X_1^{2 \kappa} X_2^{2 \kappa^2}\)
  holds.
  \cref{Density increment} implies that there exist \(n \in \mathbb{Z}_S\),
  a constant \(C_\kappa \geq 1\) depending only on \(\kappa\)
  and a positive integer \(\alpha \leq C_\kappa M_h X_2^{\kappa^2}\) 
  such that the density of \(A\) in \(n + \alpha \mathcal{S}(X_1)\) 
  is at least \(\delta_0 + \frac{\delta_0^{2^{\kappa-1}+1}}{2^{2^{\kappa + 1}}}\).
  Assume that \(C_\kappa \geq 2^{2^{\kappa + 1} + 1}\).
  Write \(\alpha = um\) where \(m\) is the largest factor of \(\alpha\)
  with \((m,q) = 1\).
  \cref{Auxiliary avoiding} implies that
  there exists an \(S\)-intersective polynomial \(h_m(x) \in \mathbb{Z}[x]\)
  of degree \(\kappa\) with 
  \(M_{h_m} \ll_\kappa M_h^{\kappa + 1} X_2^{\kappa^3}\)
  such that for
  \(
    B =
    \left\{  
      x \in \mathbb{Z}_S : n + m x \in A
    \right\}
  \)
  we have
  \[
    h_m(\mathbb{Z}_S) \cap (B - B) \subseteq \{0\}.
  \]
  Write \(B' = \left\{ x \in \mathcal{S}(X_1) : n + \alpha x \in A \right\}\) and
  note that
  \[
    \frac{1}{u} h_m(\mathbb{Z}_S) \cap (B' - B') \subseteq \{0\}.
  \]
  Take \(v = \lceil \log_2 (C_\kappa M_h X_2^{\kappa^2}) \rceil\) and
  note that \(u\) divides \(q^v\).
  Observe that \(h'(x) = \frac{q^v}{u} h_m(x) \in \mathbb{Z}[x]\)
  is an \(S\)-intersective polynomial with 
  \(M_{h'} \ll_{\kappa, q} M_h^{q + \kappa + 1} X_2^{\kappa^3 + \kappa^2 q}
  \ll M_h^{4 \kappa q} N^{1/ 4\kappa^{r-3}}\)
  and
  \[
    h'(\mathbb{Z}_S) \cap (q^v B' - q^v B') \subseteq \{0\}
  \]
  holds.
  Since \(N \gg_\kappa M_h^{8 \kappa}\) we have
  \(X_1 - v \geq N^{1/8\kappa}\).
  Write 
  \[
    k =
    \left\lfloor \frac{q^v X_1}{X_1 - v} \right\rfloor
  \]
  and observe that 
  \[
    q^v \mathcal{S}(X_1)
    =
    \left( 
      \bigsqcup_{i=0}^{k-1} \big( \mathcal{S}(X_1 - v) + i(X_1 - v) \big) 
    \right)
    \bigsqcup
    E,
  \]
  where \(E\) is a subset of \(q^v \mathcal{S}(X_1)\) 
  of size at most \(|\mathcal{S}(X_1 - v)|\).
  For every \(0 \leq i \leq k-1\) write 
  \[
    B_i = 
    (q^v B') \cap \left( \mathcal{S}(X_1 - v) + i(X_1 - v) \right),
  \]
  and note that 
  \begin{align*}
    \delta_0 + \frac{\delta_0^{2^{\kappa-1}+1}}{2^{2^{\kappa + 1}}}
    &
    \leq
    \frac{|B'|}{|\mathcal{S}(X_1)|} \\
    &
    \leq
    \frac{\sum_{i=0}^{k-1} |B_i|}{k |\mathcal{S}(X_1 - v)|}
    +
    \frac{|E|}{|\mathcal{S}(X_1)|} \\
    &
    \leq
    \frac{\sum_{i=0}^{k-1} |B_i|}{k |\mathcal{S}(X_1 - v)|}
    +
    \frac{1}{q^v}
  \end{align*}
  holds.
  Since \(q^v \geq C_\kappa X_2 \geq C_\kappa \delta_0^{-2^\kappa}\),
  we obtain that 
  \[
    \sum_{i=0}^{k-1} \frac{|B_i|}{k |\mathcal{S}(X_1 - v)|}
    \geq
    \delta_0 + \frac{\delta_0^{2^{\kappa-1}+1}}{2^{2^{\kappa + 1} + 1}},
  \]
  and consequently, there exists \(0 \leq i \leq k-1\) such that 
  \[
    \frac{|B_i|}{|\mathcal{S}(X_1 - v)|}
    \geq
    \delta_0 + \frac{\delta_0^{2^{\kappa-1}+1}}{2^{2^{\kappa + 1} + 1}}.
  \]
  Write \(N_1 = X_1 - v\), \(c = 1 / 2^{2^{\kappa + 1} + 1}, C = 2^{\kappa-1}+1\)
  and \(\delta_1 = \delta_0 + c \delta_0^C\).
  Since \(N \geq \delta_0^{- 8 \kappa}\),
  there exists 
  \[
    A' \subseteq
    \left\{  
      x \in \mathcal{S}(N_1) :
      x + i N_1 \in B_i
    \right\}
  \]
  with density \(\delta' \in [\delta_1, 2\delta_1]\) in \(\mathcal{S}(N_1)\).
  This concludes the proof. 
\end{proof}

Let \(h(x) \in \mathbb{Z}[x]\) be an \(S\)-intersective polynomial
and \(A\) be a subset of \(\mathcal{S}(N)\) such that 
the difference set \(A-A\) avoids \(h(x)\) 
for every \(x \in \mathbb{Z}_S\) with \(h(x) \neq 0\).
If \(N\) is sufficiently large in terms of  
the density of \(A\) in \(\mathcal{S}(N)\),
then a repeated application of \cref{Iteration lemma}
yields a subset of density more than \(1\) which is not possible.
Hence, we prove \cref{Quantitative S-intersective} as follows.

\begin{proof}[Proof of \cref{Quantitative S-intersective}]
  Let us take \(h_0(x) = h(x)\),
  \(N_0 = N\), \(A_0 = A\) and 
  \(\delta_0 = |A| / |\mathcal{S}(N)|\).
  Consider the positive constants \(c, C\) as in \cref{Iteration lemma},
  and for every nonnegative integer \(i\) define 
  \(
    \delta_{i+1} = 
    \delta_i + c \delta_i^C.
  \)
  Let \(t\) be the smallest positive integer such that \(\delta_t > 1\)
  and note that \(t \leq \lceil 1/c \delta_0^C \rceil\).
  Let \(r = \lceil \log_\kappa (t (32 \kappa q)^t) \rceil + t + 3\) and
  assume that 
  \[
    N_0 \geq 
    \left(  
      \delta_0^{- 2^{\kappa + 3} \kappa^r q} 
      (C_{\kappa, q}^t M_{h_0})^{(8 \kappa q)^{t}}
    \right)^{(16 \kappa)^t}
  \]
  for a sufficiently large constant \(C_{\kappa, q} \geq 1\) 
  depending only on \(\kappa\) and \(q\).

  Since \(N_0 \gg_\kappa \delta_0^{- 2^{\kappa + 3} \kappa^r q} M_{h_0}^{8 \kappa}\),
  \cref{Iteration lemma} implies that there exist 
  an \(S\)-intersective polynomial \(h_1(x) \in \mathbb{Z}[x]\) 
  of degree \(\kappa\) with 
  \(M_{h_1} \ll_{\kappa, q} M_{h_0}^{4 \kappa q} N^{1 / 4\kappa^{r-3}}\),
  an integer \(N_0^{1/8\kappa} \leq N_1 \leq 2N_0^{1/8\kappa}\) and a subset 
  \(A_1\) of \(\mathcal{S}(N_1)\) of density 
  \(|A_{1}| / |\mathcal{S}(N_{1})| \in [\delta_{1}, 2 \delta_{1}]\)
  satisfying 
  \(
    h_{1}(\mathbb{Z}_S) \cap (A_{1} - A_{1}) \subseteq \left\{ 0 \right\}.
  \)  
  If \(t = 1\) then we get a contradiction.

  Assume that \(t \geq 2\), and
  let \(1 \leq i \leq t-1\) be an integer.
  Assume that
  \cref{Iteration lemma} can be applied 
  \(i\) times iteratively.
  Then we obtain that there exist 
  integers \(N_1, \dots, N_{i}\) with 
  \(N_{j-1}^{1/8\kappa} \leq N_{j} \leq 2 N_{j-1}^{1/8\kappa}\),
  subsets \(A_1 \subseteq \mathcal{S}(N_1), \dots, 
  A_i \subseteq \mathcal{S}(N_i)\) with 
  \(|A_{j}| / |\mathcal{S}(N_{j})| \in [\delta_{j}, 2 \delta_{j}]\), and 
  \(S\)-intersective polynomials 
  \(h_1(x), \dots, h_{i}(x) \in \mathbb{Z}[x]\) 
  of degree \(\kappa\)
  satisfying
  \(M_{h_{j}} \ll_{\kappa, q} M_{h_{j-1}}^{4 \kappa q} N_{j-1}^{1 / 4\kappa^{r-3}}\),
  \(N_{j-1} \gg_\kappa \delta_{j-1}^{- 2^{\kappa + 3} \kappa^r q} M_{h_{j-1}}^{8 \kappa}\)
  and
  \(h_j(\mathbb{Z}_S) \cap (A_j - A_j) \subseteq \left\{ 0 \right\}\)
  for all \(1 \leq j \leq i\).
  Let \(1 \leq j \leq i\) be an integer.
  Since \(N_0 \geq 4^t\), 
  given any \(1 \leq \ell \leq j\) we have \(N_\ell \leq N_0\).
  Note that there exists a constant \(C_{0} \geq 1\) 
  depending only on \(\kappa\) and \(q\) such that
  \begin{align*}
    M_{h_{j}} 
    &\leq C_0 M_{h_{j-1}}^{4 \kappa q} N_{j-1}^{1 / 4\kappa^{r-3}} \\
    &\leq
    C_{0}^{1 + \dots + (4 \kappa q)^{j-1}}
    M_{h_0}^{(4 \kappa q)^j} N_0^{(4 \kappa q)^{j-1} / 4\kappa^{r-3}} 
    N_1^{(4 \kappa q)^{j-2} / 4\kappa^{r-3}} \cdots N_{j-1}^{1 / 4\kappa^{r-3}} \\
    &\leq 
    \left( 
      C_{0}^{t} M_{h_0} N_0^{t / 4\kappa^{r-3}} 
    \right)^{(4 \kappa q)^{t-1}}
  \end{align*}
  and this implies that 
  \begin{align*}
    \delta_{j}^{- 2^{\kappa + 3} \kappa^r q} M_{h_{j}}^{8 \kappa}
    \ll_{\kappa, q}
    \delta_{0}^{- 2^{\kappa + 3} \kappa^r q}
    (C_{0}^t M_{h_0})^{(8 \kappa q)^{t}} N_0^{t (4q)^{t} / 2 \kappa^{r - t - 3}}
    \ll_\kappa
    N_0^{(1/ 8\kappa)^t}
    \leq N_j
  \end{align*}
  holds.
  Hence, \cref{Iteration lemma} implies that there exist 
  an \(S\)-intersective polynomial \(h_{i+1}(x) \in \mathbb{Z}[x]\) 
  of degree \(\kappa\) with 
  \(M_{h_{i+1}} \ll_{\kappa, q} M_{h_i}^{4 \kappa q} N_i^{1 / 4 \kappa^{r-3}}\),
  an integer \(N_i^{1/8\kappa} \leq N_{i+1} \leq 2 N_i^{1/8\kappa}\) and a subset 
  \(A_{i+1}\) of \(\mathcal{S}(N_{i+1})\)
  of density \(|A_{i+1}| / |\mathcal{S}(N_{i+1})| \in [\delta_{i+1}, 2 \delta_{i+1}]\)
  such that 
  \(
    h_{i+1}(\mathbb{Z}_S) \cap (A_{i+1} - A_{i+1}) \subseteq \left\{ 0 \right\}
  \)
  holds.

  If for some \(1 \leq i \leq t-1\), 
  the density of \(A_{i+1}\) in \(\mathcal{S}(N_{i+1})\) is more than \(1\)
  then we get a contradiction, otherwise, by induction, 
  we can apply \cref{Iteration lemma} iteratively \(t\) times.
  This yields that there exists a subset of density more than \(1\)
  which is not possible.
  Therefore, we deduce that 
  \[
    N \leq
    \left(  
      \delta_0^{- 2^{\kappa + 3} \kappa^r q} 
      (C_{\kappa}^t M_{h_0})^{(4 \kappa q)^{t}}
    \right)^{(16 \kappa)^t},
  \]
  and hence, we obtain that 
  \[
    \frac{|A|}{|\mathcal{S}(N)|} \ll_{\kappa, q, h}
    \frac{1}{(\log \log N)^{1/C}}.
  \]
  This proves the result.
\end{proof}

Now we prove \cref{quantitative main} using \cref{Quantitative S-intersective}.

\begin{proof}[Proof of \cref{quantitative main}]
  Let \(v\) denote the smallest nonnegative integer such that
  the polynomial \(q^{v} h(x)\) has integer coefficients.
  Note that the polynomial 
  \(\tilde{h}(x) = q^{v} h(x)\) 
  is an \(S\)-intersective polynomial. 
  Let \(\delta\) denote the density of \(A\) in \(\mathcal{S}(N)\).
  Note that 
  \[
    q^{v} A 
    \subseteq
    q^{v} \mathcal{S}(N)
    \subseteq
    \bigsqcup_{n=0}^{q^{v}-1} \left( nN + \mathcal{S}(N) \right).
  \]
  Therefore, by the pigeonhole principle  
  there exists a nonnegative integer \(n\) such that the density of \(q^{v} A\)
  in the set \(n + \mathcal{S}(N)\) is at least \(\delta/q^{v}\).
  Write \(\tilde{A} = (q^{v} A) \cap (n + \mathcal{S}(N))\)
  and note that 
  \(\tilde{h}(\mathbb{Z}_S) \cap (\tilde{A} - \tilde{A}) \subseteq \left\{ 0 \right\}\).
  \cref{Quantitative S-intersective} implies that 
  there exists a positive constant \(\varepsilon\) depending only on \(\kappa\)
  such that 
  \[
    \frac{|\tilde{A}|}{|\mathcal{S}(N)|}
    \ll_{\kappa, q, h}
    \frac{1}{(\log \log N)^\varepsilon}.
  \]
  This implies that 
  \[
    \frac{|A|}{|\mathcal{S}(N)|}
    \ll_{\kappa, q, h}
    \frac{1}{(\log \log N)^\varepsilon}.
  \]
\end{proof}

\section*{Acknowledgements}

The author is grateful to his thesis supervisors, 
Jyoti Prakash Saha and Saurabh Shrivastava, 
for suggesting this problem and their support during the preparation of this article.
He acknowledges the fellowship from the Council of Scientific and 
Industrial Research (CSIR), India, file no.~09/1020(17125)/2023-EMR-I,
during the Ph.D. program at IISER Bhopal.

\section*{AI declaration}

This manuscript is entirely human-generated and written solely by the author. 
Artificial intelligence was not used at any stage of its preparation.

\end{document}